\documentclass[a4paper]{amsart}
\usepackage{amssymb,bm,bbm,amscd}
\usepackage{comment} %

\usepackage{xcolor} 

\renewcommand{\epsilon}{\varepsilon}
\renewcommand{\phi}{\varphi}

\bmdefine{\ba}{a}
\bmdefine{\bb}{b}
\bmdefine{\be}{e}
\bmdefine{\bE}{E}
\bmdefine{\bh}{h}
\bmdefine{\bg}{g}
\bmdefine{\bk}{k}
\bmdefine{\bp}{p}
\bmdefine{\bx}{x}
\bmdefine{\by}{y}
\bmdefine{\bs}{s}
\bmdefine{\bt}{t}
\bmdefine{\bu}{u}
\bmdefine{\bv}{v}
\bmdefine{\bw}{w}
\bmdefine{\bep}{\epsilon}

\newcommand{\R}{{\mathbb R}}

\newcommand{\Z}{{\mathbb Z}}

\newcommand{\CC}{{\mathcal C}}
\newcommand{\SSS}{{\mathcal S}}
\newcommand{\N}{{\mathbb N}}
\newcommand{\LL}{{\mathcal L}}

\newcommand{\A}{{\mathcal A}}
\newcommand{\F}{{\mathcal F}}
\newcommand{\T}{{\mathcal T}}
\newcommand{\W}{{\mathcal W}}

\newcommand{\su}{{\mathrm su}}

\newcommand{\ov}{\overline}
\newcommand{\un}{\underline}
\newcommand{\wi}{\widetilde}

\newtheorem{theorem}{THEOREM}
\newtheorem{lem}{LEMMA}

\newtheorem{cor}{COROLLARY}
\newtheorem{claim}{CLAIM}
\newtheorem{prop}{PROPOSITION}

\newtheorem{rem}{REMARK}

\newcommand{\Romannum}[1]{\uppercase\expandafter{\romannumeral#1}}
\makeatletter
  
  \@addtoreset{equation}{section}
\makeatother

\makeatletter
\@namedef{subjclassname@2020}{\textup{2020} Mathematics Subject Classification}
\makeatother

\title[Bifurcations in inhomogeneous multiplicative spectra]{Staircase bifurcations in inhomogeneous multiplicative spectra}

\author{Hajime Kaneko}
\address{Institute of Mathematics, University of Tsukuba, 1-1-1 Tenodai, Tsukuba, Ibaraki, 305-8571, Japan}
\email{kanekoha@math.tsukuba.ac.jp}



\begin{document}

\begin{abstract}
We study the inhomogeneous multiplicative spectrum
\[
\LL(b;\eta)=
\left\{
\limsup_{n\to\infty}\|\xi\cdot b^n-\eta\|
\;\middle|\;
\xi\in\mathbb{R}
\right\},
\]
where $b\geq 10$ is an integer and $\eta$ is a real parameter.  Motivated by open dynamical systems with a
moving hole and by the symbolic description of extremal expansions, we analyze
how the discrete part of $\LL(b;\eta)$ changes as $\eta$ varies.  We first prove
that the minimum $f(\eta)=\min\LL(b;\eta)$ is continuous.  
We then show that, for $\eta\geq b^{-2}/2$ sufficiently close to $b^{-2}/2$, the part of the spectrum below its minimal limit point consists of only one point. 
We also construct a sequence of parameters approaching  $b^{-2}/2$ from below such that 
the discrete part of each corresponding spectrum consists of exactly two points. 
Our main result concerns
the phase transition near $\eta=0$.  Using the substitution $\tau(1)=2$,
$\tau(2)=211$, we construct finite words $U^{(n)}$ and $W^{(n)}$ which determine
the relevant extremal symbolic patterns.  For a sequence of parameters
$p_k(\delta)\to0$, we explicitly determine the set
$[0,g(p_k(\delta)))\cap\LL(b;p_k(\delta))$, where $g(\eta)$ denotes the minimal
limit point of $\LL(b;\eta)$, and show that its cardinality is $k+2$.  Thus the
inhomogeneous spectrum exhibits a staircase-type bifurcation governed by explicit
substitution-generated words.
\end{abstract}

\maketitle

\section{Introduction}\label{sec:int}

Open dynamical systems with holes have been intensively studied in recent years,
especially for piecewise expanding interval maps and $\beta$-transformations.
A central theme in this area is that the position of the hole may drastically
change the structure of the survivor set, its topological entropy, and the
associated bifurcation set.
In many cases, such phase transitions are governed by delicate word combinatorics,
including lexicographic constraints, extremal words, substitutions, and
Farey-type constructions; see, for instance,
\cite{AllaartKongPreprint2023,AllaartKongGeneralCase,BakerKong2020}.
From this point of view, it is natural to ask whether analogous phenomena also
occur in arithmetic spectra defined by multiplicative dynamics.

For a real number $x$, we put 
\[\|x\|:=\min\{|x-n|\mid n\in \Z\}.\]
The purpose of this note is to study such a phenomenon for the inhomogeneous
multiplicative spectrum
\[
\LL(b;\eta)
 :=
 \left\{
   \limsup_{n\to\infty}\|\xi\cdot b^n-\eta\|
   \;\middle|\;
   \xi\in\mathbb{R}
 \right\},
\]
where $b$ is an integer greater than 1 and $\eta\in\mathbb{R}$ is a parameter. 
In Section \ref{sec:closed} we shall show that $\LL(b;\eta)$ is a closed set in $[0,1/2]$.
This family may be regarded as an arithmetic analogue of an open system with a
moving hole: changing $\eta$ modifies the extremal condition that selects the
admissible symbolic patterns, and this in turn changes the isolated values and
the first accumulation point of the spectrum.
Thus, instead of studying the entropy or the Hausdorff dimension of survivor
sets, we focus on the discrete part of $\LL(b;\eta)$ and on its minimal limit
point
\[
g(\eta):=\text{the minimal limit point of }\LL(b;\eta)
\]
under the assumption that $b\geq 10$. 
Here, we call $\LL(b;\eta)\cap [0,g(\eta))$ the discrete part of $\LL(b;\eta)$. 

We first observe that $1/2$ is an accumulation point
of $\LL(b;\eta)$.
Let $T_b(x)=bx\bmod 1$ and
$z=(\eta+1/2)\bmod 1$.
Since the periodic points of $T_b$ are dense in $[0,1)$,
we can choose a sequence of periodic points $x_j$
converging to $z$ such that their orbits avoid $z$.
Indeed, if $z$ is not periodic, no periodic orbit
contains $z$.
If $z$ is periodic, it suffices to choose $x_j$
outside the finite orbit of $z$, since any two
periodic orbits are either identical or disjoint.
Using the notation of Section \ref{sec:main}, we obtain by periodicity 
\[
\|x_j-\eta\|\leq H_\eta(x_j)<1/2,
\]
and hence $H_\eta(x_j)\to 1/2$ as $j\to\infty$.
Thus, the set of accumulation points of
$\LL(b;\eta)$ is nonempty and compact.
In particular, $g(\eta)$ is well defined.

In the theory of expansions in non-integer bases, word combinatorics has long
played a fundamental role.
In particular, the work of Pieter Allaart and Derong Kong on $\beta$-transformations with holes 
provides a relation between word combinatorics and set-valued bifurcation
\cite{AllaartKongGeneralCase}.
One of the motivations of the present note is that similar combinatorial devices
also appear in the study of the spectrum $\LL(b;\eta)$, although the object of
interest is different from univoque expansions or survivor sets.

Our approach is symbolic.
For a suitable $\eta$-dependent order on infinite words, we introduce the notions
of sup words and limsup words, and we study how they determine the smallest
isolated values and the first accumulation point of $\LL(b;\eta)$. 
The extremal words thus depend on $\eta$, in contrast with the
homogeneous case $\eta=0$, where the relevant extremal structure is fixed.
In particular, the parameter $\eta$ plays a role analogous to that of the hole
position in open dynamical systems.
Varying $\eta$ can change the symbolic order and the discrete part of the spectrum. 

We observe that the behavior of $\LL(b;\eta)$ near $\eta=b^{-2}/2$ is already
nontrivial.
We then show that, for $\eta\geq b^{-2}/2$ sufficiently close to $b^{-2}/2$, the part of the spectrum below its minimal limit point consists of only one point. 
We also construct a sequence of parameters approaching  $b^{-2}/2$ from below such that the discrete part of each corresponding spectrum consists of exactly two points.  
This shows that the discrete part of $\LL(b;\eta)$ can be much smaller than in
the homogeneous case.

Our main result concerns the phase transition near $\eta=0$.
Using the substitution
\[
\tau(1)=2,\qquad \tau(2)=211,
\]
we construct finite words $U^{(n)}$ and $W^{(n)}$ which govern the relevant
symbolic extremality.
We construct a sequence of pairwise disjoint parameter intervals
$I_k$ ($k\geq 1$) accumulating at $\eta=0$.
For every $\eta\in I_k$, we explicitly determine
the discrete part
\[
[0,g(\eta))\cap \LL(b;\eta)
\]
and show that it consists of exactly $k+2$ elements.
Thus, the cardinality of the discrete part exhibits
a staircase-type bifurcation near $\eta=0$.
This provides an arithmetic counterpart of the plateau and bifurcation phenomena
familiar from open dynamical systems with a moving hole.

Therefore, the present note lies at the intersection of three themes:
multiplicative Diophantine spectra, word combinatorics in non-integer expansions,
and bifurcation theory for open dynamical systems.
Its main contribution is to show that, even in this arithmetic setting, the
variation of a parameter may produce a highly structured discrete phase transition,
and that this transition is controlled by explicit extremal words generated by a
substitution.
We hope that this viewpoint will be useful for further investigations of
inhomogeneous multiplicative spectra in other bases, as well as for possible
connections with $\beta$-transformations and symbolic open systems.

\section{Main results}\label{sec:main}
Throughout this note, we denote the set of nonnegative integers (resp. positive integers) by $\N$ (resp. $\Z^{+}$). 
Let $\A$ be a finite nonempty set. 
We write $\A^{*}$ for the set of all finite words over $\A$ and  $\mathcal{A}^{+}$ for the set of all nonempty finite words over $\A$. 
Here $\emptyset$ denotes the empty word. 
For any $v\in \mathcal{A}^{*}$, let $|v|$ be its length. 
For any sequence $\un{t}=(t_n)_{n\geq 1}$, we define $\sigma(\un{t})$ by $\sigma(\un{t})=(t_{n+1})_{n\geq 1}$. Let $\prec$ be a total order on 
\[\A^{\Z^{+}}=\{(t_n)_{n\geq 1}\mid t_n\in \A\mbox{ for any }n\geq 1\}. \] 
When $\un{t}\in \A^{\Z^{+}}$ satisfies 
\[\un{t}=\sup\{\sigma^n(\un{t})\mid n\geq 0\} \quad 
(\mbox{resp. }\un{t}=\limsup_{n\to\infty} \sigma^n(\un{t})), \]
where we take the supremum (resp. the limit superior) with respect to $\prec$, we call $\un{t}$ a sup word (resp. a limsup word) with respect to $\prec$ 
whenever the indicated suprema and limsups exist. We also define inf words and liminf words.  
Throughout this note, we denote $\ov{a}:=-a$ for each integer $a$. 
For any real number $x$, we denote the integral and fractional parts 
by $\lfloor x\rfloor$ and $\{x\}$, respectively. 
Moreover, put 
\begin{align*}
f(\eta)&:=\min\LL(b;\eta). 
\end{align*}
For any bounded real sequence $\un{\xi}=(\xi_n)_{n\geq 1}$, put 
\begin{align*}
\phi(\un{\xi})&:=\sum_{n=1}^{\infty}\frac{\xi_n}{b^n}.
\end{align*}
Moreover, for any fixed real number $\eta$, we set 
\begin{align*}
H_{\eta}(\xi)&:=\limsup_{n\to\infty}\|\xi\cdot b^n-\eta\|.
\end{align*}
If $\eta$ is clear from the context, we write $H$ for $H_{\eta}$. 
Since $\|x-y\|\leq |x-y|$ for all real numbers $x,y$, we obtain the following result.  
\begin{prop}\label{prop:f-continuous}
The function $f$ is 1-Lipschitz. 
\end{prop}
In fact, the reverse triangle inequality for the distance to the nearest integer gives
$|H_\eta(\xi)-H_{\eta'}(\xi)|\leq|\eta-\eta'|$ uniformly in $\xi$.
Taking infima in both directions yields $|f(\eta)-f(\eta')|\leq|\eta-\eta'|$.
The infima are attained by Proposition \ref{prop:closedness}.

The discrete part of $\LL(b;\eta)$ can take several forms. 
For instance, the discrete part of $\LL(b;0)$ is 
a countably infinite set. On the other hand, 
there exists an $\eta$ such that the discrete part of 
$\LL(b;\eta)$ consists of two points. 
\begin{prop}\label{prop:near-one-over-200}
Assume that $b\geq 10$.
Then there exists a positive constant $\delta=\delta(b)$, depending on $b$, satisfying the following: \\
(1) For any $\eta\in (-\delta+b^{-2}/2,\delta+b^{-2}/2)$, 
\[
\phi(10^{\infty})-\eta\in \LL(b;\eta).
\]
(2) For any $\eta\in [b^{-2}/2,\delta+b^{-2}/2)$, 
\begin{align}\label{eqn:3-1}
\LL(b;\eta)\cap [0, \phi(10^{\infty})-\eta)=
\{\eta\}.
\end{align}
Moreover, for any positive real number $\epsilon$, the set 
$\LL(b;\eta)\cap [0, \epsilon+\phi(10^{\infty})-\eta]$ is infinite. In particular, $g(\eta)=\phi(10^{\infty})-\eta$.\\
(3) For any $\eta\in (-\delta+b^{-2}/2,b^{-2}/2)$, the set 
$\LL(b;\eta)\cap [0, \phi(10^{\infty})-\eta)$ is infinite. 
\end{prop}

\begin{prop}\label{prop:eta-k}
Suppose that $b\geq 10$. 
Let $k$ be a positive integer. 
Put 
\[
\eta_k:=\frac12\left(\frac{1}{b^2}-\frac1{b^{k+2}}+\frac{1}{b^{k+4}}
\right).
\]
Suppose that $k$ is sufficiently large in terms of $b$. Then 
\begin{align}\label{eqn:4-0-2}
g(\eta_k)=
\phi(10^{k+1}\ov{1}(10^k\ov{1})^{\infty})-\eta_k
\big(=\phi(10^{k+1}(\ov{1}10^k)^{\infty})-\eta_k\big)
\end{align}
and 
\begin{align}\label{eqn:4-0-5}
[0,g(\eta_k))\cap \LL(b;\eta_k)=
\{\eta_k,\eta_k+\phi((1\ov{1}0^k)^{\infty})\}.  
\end{align}
Moreover, we have for any $\ell\geq 0$ that 
\begin{align}\label{eqn:4-1}
\rho_{\ell}^{(k)}:=
\phi\left(\big(10^{k+1}\ov{1}(10^k\ov{1})^{\ell}\big)^{\infty}\right)-\eta_k\in \LL(b;\eta_k)
\end{align}
where 
\begin{align}\label{eqn:4-2}
\lim_{\ell\to\infty}\rho_{\ell}^{(k)}=g(\eta_k).
\end{align}
\end{prop}

\subsection{Phase transition at $\eta=0$}
Let $\tau: \{1,2\}^{*}\to \{1,2\}^{*}$ be a substitution defined by 
$\tau(1)=2, \tau(2)=211$. We define the sequence $(A^{(n)})_{n\geq 0}$ 
of finite words by $A^{(0)}:=1$ and $A^{(n)}:=\tau^{n}(A^{(0)})$ 
for $n\geq 1$, 
where $\tau^n$ denotes the $n$-fold iterate of $\tau$. 
For instance, $A^{(1)}=2, A^{(2)}=211, A^{(3)}=21122$. 
For any $n\geq 1$, we see that $A^{(n)}$ is a prefix of $A^{(n+1)}$. 
Put $A^{(n)}=:A_1^{(n)}A_2^{(n)}\ldots A_{L(n)}^{(n)}$, where 
$L(n)=|A^{(n)}|$. It is easily seen by induction on $n$ that, 
for any $n\geq 0$, 
$L(n)$ is odd and 
\[
\sum_{j=1}^{L(n)}A_j^{(n)}=2^n.
\]
Define the map $\iota$ on $\{1,2\}$ by $\iota(1)=\emptyset$ and 
$\iota(2)=0$. 
For any nonempty finite word $B=B_1\ldots B_m\in \{1,2\}^{+}$, we set 
\[\pi(B):=1\iota(B_1)\ov{1}\iota(B_2)\ldots(-1)^{j-1}\iota(B_j)\ldots(-1)^{m-1}\iota(B_m).\]
After the relabeling $1\leftrightarrow 0$ and $2\leftrightarrow 1$, this is the map $\rho_2$ in \cite[Section 5]{Ka-St:24} on the set of nonempty finite words over $\{1,2\}$. 
For convenience, put $\pi(\emptyset):=1$. 
For instance, 
\[
\pi(22112)=10\ov{1}01\ov{1}10.
\]
We define the sequence $(U^{(n)})_{n\geq 0}$ of finite words on 
$\{\ov{1},0,1\}$ by 
\[U^{(n)}:=\pi(A^{(n)}).\]
For instance, 
$U^{(0)}=1,U^{(1)}=10, U^{(2)}=10\ov{1}1, U^{(3)}=10\ov{1}1\ov{1}010$.
Then for any $n\geq 0$, we see that $U^{(n)}$ is a prefix of 
$U^{(n+1)}$ and $|U^{(n)}|=2^n$. Put 
\[
U^{(\infty)}:=\lim_{n\to\infty}U^{(n)}\in \{\ov{1},0,1\}^{\infty}.
\]
For any $v=v_1v_2\ldots v_{\ell}$, let 
$\ov{v}:=\ov{v_1}\hspace{0.2mm}\ov{v_2}\ldots \ov{v_{\ell}}$. 
For any $1\leq i\leq j\leq \ell$, put $v[i,j]:=v_iv_{i+1}\ldots v_j$. 
Moreover, for any $\un{t}=(t_n)_{n\geq 1}\in \{\ov{1},0,1\}^{\infty}$ and 
$1\leq i\leq j\leq \infty$, let 
$\un{t}[i,j]:=t_i t_{i+1}\ldots t_j$. 
Set $W^{(n)}:=U^{(n)}\ov{U^{(n)}}$, where $|W^{(n)}|=2^{n+1}$. 
Since the length $L(n)$ of $A^{(n)}$ is odd, we see that 
\[
W^{(n)}=\pi(A^{(n)}A^{(n)})
\]
and that 
\[
W^{(\infty)}:=\lim_{n\to\infty} W^{(n)}=U^{(\infty)}. 
\]
For any $V=v_1\ldots v_{m-1}v_m\in \{1,0,\ov{1}\}^{+}$ with $v_m\ne 1$, we put 
\[
V^{+}:=v_1\ldots v_{m-1} v_m',
\]
where $v_m'=1+v_m\in\{0,1\}$. For a nonempty word $V=v_1\ldots v_m$ with $v_m\ne \ov{1},$ we write $\ov{V}^{+}:=(\ov{V})^{+}$. 
For any $n\geq 0$, we see that 1 or 10 is a suffix of $U^{(n)}$ because the length $L(n)$ of $A^{(n)}$ is odd. 
In particular, $\ov{U^{(n)}}^{+}$ and $W^{(n)+}$ can be defined. 
For instance, we have the following: 
\begin{align*}
&U^{(0)}=1, \ \ov{U^{(0)}}^{+}=0, \ W^{(0)}=1\ov{1}, \ W^{(0)+}=10,
\\
&U^{(1)}=10, \ \ov{U^{(1)}}^{+}=\ov{1}1, \
W^{(1)}=10\ov{1}0, \
W^{(1)+}=10\ov{1}1, \\
&
U^{(2)}=10\ov{1}1, \
\ov{U^{(2)}}^{+}=\ov{1}010, \\
& 
W^{(2)}
=10\ov{1}1\ov{1}01\ov{1}, 
W^{(2)+}
=10\ov{1}1\ov{1}010,
\end{align*}
and 
\begin{align*}
&U^{(3)}=
10\ov{1}1\ov{1}010, \ 
\ov{U^{(3)}}^{+}=
\ov{1}01\ov{1}10\ov{1}1,
\\
&W^{(3)}=10\ov{1}1 \ov{1}010    \ov{1}01\ov{1} 10\ov{1}0,
\\
&W^{(3)+}=10\ov{1}1 \ov{1}010    \ov{1}01\ov{1} 10\ov{1}1.
\end{align*}
\begin{prop}\label{prop:newrel}
    For any nonnegative integer $n$, we have 
    \begin{align}
    U^{(n+1)}=W^{(n)+}.
    \label{eqn:newrel}
    \end{align}
\end{prop}

Note that (\ref{eqn:newrel}) and the relation $W^{(n)}=U^{(n)}\ov{U^{(n)}}$ give an algorithm to calculate $U^{(n)}, W^{(n)}$ ($n=0,1,\ldots$). 
This construction is inspired by Nilsson's work on
shift-bounded sequences and minimal sequences
\cite[Sections 11 and 12]{nil}.
We recall the following description of the homogeneous spectrum below its first accumulation point from \cite[Theorem 3.1]{Ak-Ka:21}. See also \cite[Theorem 3 and Corollary 2]{dub:06} for earlier bounds.  
\begin{theorem}\label{thm:1}
(1) $g(0)=\phi(W^{(\infty)})$.\\
(2) \[[0,g(0))\cap \LL(b;0)=
\{0\}\cup \{\phi((W^{(j)})^{\infty})\mid j=0,1,2,\ldots\}.\]
\end{theorem}
Let $\delta$ be a real number.
Assume $b\geq 10$. 
For any $j\geq 1$, put 
\[
\rho(\delta;j):=\left(\frac{1}{3b-3}+\delta\right)\cdot \frac{1}{b^j}, 
\quad \delta_0:=\frac{b-9}{12b(b-1)}>0.
\]
Moreover, for any $k\geq 1$, set 
\[
p_k(\delta):=\rho(\delta;-1+|W^{(k)}|)=
\rho(\delta;-1+2^{k+1}).
\]
\begin{theorem}\label{thm:2}
Assume that $b\geq 10$ and $\delta_0$ is defined as above. 
Then, for every positive integer $k$ and every real number $\delta$ with $|\delta|\leq \delta_0$, the following hold. \\
(1) $g(p_k(\delta))=\phi(W^{(k)+}(\ov{U^{(k)}}U^{(k)})^{\infty})-p_k(\delta)$.\\
(2) \begin{align*}
&[0,g(p_k(\delta)))\cap \LL(b;p_k(\delta))\\&=
\{p_k(\delta)\}\cup \{p_k(\delta)+\phi((W^{(j)})^{\infty})\mid j=0,1,2,\ldots,k\}.\end{align*}
\end{theorem}
\begin{rem}\label{rem:bifurcation}
For each positive integer $k$, put
\[
I_k:=\{p_k(\delta)\mid |\delta|\leq\delta_0\}.
\]
Then the intervals $I_k$ are pairwise disjoint and
satisfy $\sup I_k\to 0$ as $k\to\infty$.
By Theorem~\ref{thm:2}, for every $\eta\in I_k$,
the discrete part
\[
[0,g(\eta))\cap \LL(b;\eta)
\]
consists of exactly $k+2$ elements.
Thus, the cardinality of the discrete part exhibits
a staircase-type bifurcation near $\eta=0$.
\end{rem}
We conclude this section by relating our words to earlier work.
Let $M(0)=01$ and $M(1)=10$, and define the forward
difference operator by
\[
\Delta((x_i)_{i\geq0}):=(x_i-x_{i-1})_{i\geq1}.
\]
With our indexing convention, we have
\[
(W^{(n)})^\infty
=\Delta((M^{n+1}(0))^\infty).
\]
Indeed, if $a=M^{n+1}(0)$ and $a^c$ denotes its binary
complement, then $M^{n+2}(0)=aa^c$.
Since $a$ begins with $0$, the first half of the cyclic
difference word of $aa^c$ is obtained from that of $a$
by increasing its last digit by one, and the second half
is the sign reversal of the first half.
The identity thus follows by induction from
\eqref{eqn:newrel} and the initial identity
$\Delta((01)^\infty)=(1\overline{1})^\infty$.

In particular, writing $(t_i)_{i\geq0}=M^\infty(0)$
for the Thue--Morse sequence, we obtain
\[
W^{(\infty)}=(t_i-t_{i-1})_{i\geq1}.
\]
For alphabets with even maximal digit $2p$,
the sequence $(p+t_i-t_{i-1})_{i\geq1}$ occurs in
the description of the Komornik--Loreti constants
(see Komornik and Loreti
\cite[Theorem 5.1 and Lemma 5.2]{KomornikLoreti2002}).

This difference structure also appears in the substitution
map $\Phi_1$ of Allaart and Kong
\cite{AllaartKongGeneralCase}.
Indeed, for a binary sequence $x=x_1x_2\cdots$,
setting $x_0=1-x_1$, we have
\[
\Phi_1(x)_i=1+x_i-x_{i-1}
\qquad(i\geq1)
\]
by their Definition 2.2.
Consequently,
\[
W^{(\infty)}
=\Phi_1(\sigma(M^\infty(0)))-1^\infty,
\]
where subtraction is taken coordinatewise
(see also the proof of their Proposition 3.6
and Remark 3.7).

Similarly, for the substitution $R$ defined by
$R(0)=01$ and $R(1)=1$ in their Remark 2.6,
we have $R^k(10)=101^k$, and hence
\[
(\overline{1}10^k)^\infty
=\Delta((R^k(10))^\infty).
\]
These identities concern the symbolic words.
The corresponding arithmetic bifurcations are
studied here independently.
\section{Proof of the closedness of $\LL(b;\eta)$}\label{sec:closed}
\begin{prop}
\label{prop:closedness}
    For any integer $b\geq 2$ and real number $\eta$, the set $\LL(b;\eta)$ is closed in $[0,1/2]$. 
\end{prop}
\begin{proof}
Set $A_\eta=\{s\in\mathbb R: |s|\leq(b+1)/2,\ s-(1-b)\eta\in\mathbb Z\}$
and $\W_\eta=A_\eta^\infty$. 
    We claim that 
    \begin{align}
        \LL(b;\eta)
        =
        \left\{
        \left.
        \limsup_{n\to\infty}\left\|\sum_{m=1}^{\infty}\frac{s_{n+m}}{b^m}\right\|
        \ \right| \
        \bs=(s_m)_{m\geq 1}\in \W_{\eta}
        \right\}.
        \label{eqn:closed}
    \end{align}
Following the idea of periodic approximation for the classical Lagrange spectrum (cf. \cite{CusickFlahive1989}), we will deduce from (\ref{eqn:closed}) that $\LL(b;\eta)=\ov{\mathcal{S}}$, where
        \begin{align*}
        \mathcal{S}:=\left\{
        \left.
        \limsup_{n\to\infty}\left\|\sum_{m=1}^{\infty}\frac{s_{n+m}}{b^m}\right\|
        \ \right| \
        \bs=(s_m)_{m\geq 1}\in \W_{\eta}, \bs\mbox{ is purely periodic}
        \right\}
    \end{align*}
    and $\ov{\mathcal{S}}$ is the topological closure of $\mathcal{S}$. 
    First we prove (\ref{eqn:closed}). We represent a real number $x$ by 
    \[x=u(x)+e(x),\]
    where $u(x)\in \Z$ and $e(x)\in[-1/2,1/2)$. Note that the representation above is uniquely determined by $x$. In particular, we have 
    \[|e(x)|=\|x\|. \]
    For any real number $\xi$ and integer $n$, we put 
    \[t_n(\xi):=b e(\xi b^{n-1}-\eta)-e(\xi b^n-\eta).\]
    Then we have 
    \[t_n(\xi)+bu(\xi b^{n-1}-\eta)-u(\xi b^n-\eta)=(1-b)\eta.\]
    Thus, we see 
    \[t_n(\xi)\equiv (1-b)\eta \pmod{\Z}.\]
    Note that $|t_m(\xi)|\leq (b+1)/2$. 
    Hence, we see $(t_m(\xi))_{m\geq 1}\in \W_{\eta}.$ 
    Telescoping gives 
    \[\sum_{j=1}^{\infty}\frac{t_{n+j}(\xi)}{b^j}=e(\xi b^n-\eta)\]
    for any integer $n\geq 0$. In particular, we obtain 
    \[\limsup_{n\to\infty}\|\xi\cdot b^n-\eta\|=\limsup_{n\to\infty}\left\|\sum_{m=1}^{\infty}\frac{t_{n+m}(\xi)}{b^m}\right\|.\]
    Conversely, let $\bs=(s_m)_{m\geq 1}\in \W_{\eta}$. 
    Put 
    \[\wi{s_m}:=s_m-(1-b)\eta\in \Z \]
    for $m=1,2,\ldots$ and 
    \[\xi':=\sum_{m=1}^{\infty}\frac{\wi{s_m}}{b^m}.\]
    Observe for any integer $n\geq 0$ that 
    \begin{align*}
        \sum_{m=1}^{\infty}\frac{s_{n+m}}{b^m}
        &=\sum_{m=1}^{\infty}
        \left((1-b)\eta+\wi{s_{m+n}}\right)b^{-m}\\
        &=-\eta+\sum_{m=1}^{\infty}
        \wi{s_{m+n}}b^{-m}\\
        &\equiv -\eta+\sum_{m=1-n}^{\infty}
        \wi{s_{m+n}}b^{-m}=-\eta+b^n\xi'\pmod{\Z}.
    \end{align*}
    Hence, we get
    \[\limsup_{n\to\infty}\|\xi'\cdot b^n-\eta\|=\limsup_{n\to\infty}\left\|\sum_{m=1}^{\infty}\frac{s_{n+m}}{b^m}
    \right\|.\]
    This proves (\ref{eqn:closed}).

We now prove $\LL(b;\eta)=\ov{\mathcal{S}}$.
Define $F(x):=\|\sum_{m\geq1}x_m b^{-m}\|$ on $\W_\eta$.
The oscillation of $F$ on any cylinder of length $m$ is at most
$\epsilon_m=(b+1)b^{-m}/(b-1)$. \par
Let $h\in \LL(b;\eta)$. By (\ref{eqn:closed}), choose $x\in \W_{\eta}$ with $h=\limsup_n F(\sigma^n x)$. For each $m$, choose $i<j$ with $j-i\geq m$
such that $F(\sigma^i x)>h-1/m$, $F(\sigma^n x)<h+1/m$ for all $n\geq i$,
and $\sigma^i x,\sigma^j x$ agree on their first $m$ digits.
This is possible by the finiteness of $A_\eta$ and the definition of the limsup.
Repeat $x_{i+1}\cdots x_j$ periodically. Each length-$m$ window starting
in the first period agrees with the corresponding window of $\sigma^i x$,
including those crossing the boundary. Thus the maximum of $F$ on this
periodic orbit differs from $h$ by at most $1/m+\epsilon_m$, which implies $\LL(b;\eta)\subset \ov{\mathcal{S}}$ because $\lim_{m\to\infty} (1/m+\epsilon_m)=0$. 

Conversely, let $h\in \ov{\mathcal{S}}$. 
Choose periodic words $y_j$, rotated so that $F(y_j)$ is maximal on the orbit of $y_j$, with $F(y_j)\to h$ as $j\to \infty$. 
By compactness, pass to a subsequence such that $y_j$ and $y_{j+1}$
agree on their first $j$ digits. 
Indeed, from a convergent subsequence choose the $j$th term to agree with the limit on its first $j$ digits. 
Concatenate blocks consisting of whole
periods of $y_j$, one block per $j$, each of length at least $j$.
At every position in block $j$ the next $j$ digits, starting there, agree
with the corresponding digits of $y_j$. Thus $F$ is at most
$F(y_j)+\epsilon_j$ there and differs from $F(y_j)$ by at most
$\epsilon_j$ at the block start. The resulting limsup is $h$, which implies that $\ov{\mathcal{S}}\subset\LL(b;\eta)$. 
Thus $\LL(b;\eta)$ is closed.

\end{proof}

We use the same notation as in the proof of Proposition \ref{prop:closedness}. 
\begin{lem}\label{lemma:condforthreeletters}
    Let $b$ be an integer greater than 1. Let $\xi$ and $\eta$ be real numbers. \\
    (1) Suppose 
    \begin{align}
        \label{eqn:condforthreeletters}
        (b+1)H_{\eta}(\xi)+(b-1)|\eta|<2.
    \end{align}
    Then there exists a suitable sequence $(a_m)_{m\geq 1}\in \{-1,0,1\}^{\infty}$ such that 
    \[\xi b^n\equiv \sum_{m=1}^{\infty}\frac{a_{n+m}}{b^m}\mod \Z\]
    for any sufficiently large $n$. \\
    (2) Assume that 
    \[b\geq 10, \quad |\eta|\leq \frac1{b^{2}}, \quad H_{\eta}(\xi)\leq \frac1b. \]
    Then (\ref{eqn:condforthreeletters}) holds.\\
    (3) Suppose that $b\geq 10$, $|\eta|\leq b^{-2}$ and $\bs=(s_n)_{n\geq 1}\in \{-1,0,1\}^{\infty}$. Then 
    \[H_{\eta}(\phi(\bs))=
    \limsup_{n\to\infty}|\phi(\sigma^n(\bs))-\eta|.\]
\end{lem}
\begin{proof}
The second statement of Lemma \ref{lemma:condforthreeletters} is clear because 
    \begin{align*}
        (b+1)H_{\eta}(\xi)+(b-1)|\eta|
        \leq 
        1+\frac1b+(b-1)\cdot
            \frac1{b^2}<2.
    \end{align*}
The third assertion follows from 
$b^n\phi(\bs)\equiv \phi(\sigma^n \bs) \pmod{\Z}$ and 
\[|\phi(\sigma^n(\bs))-\eta|\leq \frac1{b-1}+\frac1{b^2}<\frac12 \mbox{ for any $n\geq 0$}.\]
In what follows, we prove the first statement of Lemma \ref{lemma:condforthreeletters}.  We put 
\begin{align*}
    e_n&:=e(\xi b^n-\eta),\\
    a_n&:=t_n(\xi)-(1-b)\eta=b e_{n-1}-e_n-(1-b)\eta\in \Z . 
\end{align*}
Take a sufficiently small positive real number $\varepsilon$ such that 
\[(b+1)(H_{\eta}(\xi)+\varepsilon)+(b-1) |\eta| <2.\]
For any sufficiently large $n$, we have by (\ref{eqn:condforthreeletters}) that 
\[
|a_n|\leq (b+1)(H_{\eta}(\xi)+\varepsilon)+(b-1) |\eta| <2,
\]
which implies that $a_n\in \{-1,0,1\}$. 
By the proof of Proposition \ref{prop:closedness}, we see 
\begin{align*}
    e_n&=\sum_{j=1}^{\infty}\frac{t_{n+j}(\xi)}{b^j}
    =\sum_{j=1}^{\infty}\frac{(1-b)\eta+a_{n+j}}{b^j}=-\eta+\sum_{j=1}^{\infty}\frac{a_{n+j}}{b^j},
\end{align*}
which implies that 
\[\xi b^n\equiv \sum_{j=1}^{\infty}\frac{a_{n+j}}{b^j} \mod \Z .\]
Replacing the finitely many exceptional digits by zeros leaves this congruence unchanged for all sufficiently large $n$. 
\end{proof}

\section{Proofs of Propositions \ref{prop:near-one-over-200} and \ref{prop:eta-k}}\label{sec:pro_before}
We use Lemma \ref{lemma:condforthreeletters} to reduce both proofs to sequences over $\{\ov{1},0,1\}$. 
For $b\geq 10$, $\phi$ is strictly increasing in lexicographic order on this space. 
Indeed, if two words first differ at position $i$, their values differ by at least $b^{-i}(1-2/(b-1))>0$. 
When $|\eta|\leq b^{-2}$, any word starting with zero gives a smaller distance from $\eta$ than any word starting with a nonzero digit, since 
\[
\frac{1}{b^2}+\frac{1}{b(b-1)}<\frac{1}{b}-\frac{1}{b^2}-\frac{1}{b(b-1)}.
\]

\begin{proof}[Proof of Proposition \ref{prop:near-one-over-200}]
We may take $\delta=1/(4b^2)$. The first assertion follows from 
\[
H_{\eta}(\phi(10^110^2\ldots 10^m\ldots))=\phi(10^{\infty})-\eta>|\phi(0^{\infty})-\eta|=\eta.
\]
For the proof of the second statement, suppose that $\eta\geq b^{-2}/2$ and 
$\eta-b^{-2}/2$ is sufficiently small. 
Note that for any $\un{t}=(t_n)_{n\geq 1}\in 
\{\ov{1},0,1\}^{*}\{0\}^{\infty}$, we have 
$H\circ \phi(\un{t})=\eta$. 
By Lemma \ref{lemma:condforthreeletters}, it suffices to show for any 
\[\un{t}=(t_n)_{n\geq 1}\in \{\ov{1},0,1\}^{\infty}
\backslash 
\{\ov{1},0,1\}^{*}\{0\}^{\infty}
\]
that 
\begin{align}\label{eqn:pr_3-1}
H\circ \phi(\un{t})\geq \phi(10^{\infty})-\eta.
\end{align}
If $\un{t}\in \{0,1\}^{\infty}$, then (\ref{eqn:pr_3-1}) is clear because 
$1$ appears infinitely many times in $\un{t}$. In what follows, we may assume, after discarding a finite prefix if necessary, that $\ov{1}$ appears infinitely many times in $\un{t}$. 
Suppose that $10^k$ appears in $\un{t}$ for every $k\geq 0$. 
Then a subsequence of shifts converges to $10^{\infty}$. 
Hence (\ref{eqn:pr_3-1}) holds. Thus, we may assume that there exists 
an 
upper bound $k_0$ for $k$ such that $10^k$ appears in $\un{t}$. 
Next, we assume that the word $10^k 1$ appears infinitely 
many times in $\un{t}$ for some $k$. Then we have 
\[
H(\phi(\un{t}))\geq \phi(10^k1\ov{1}^{\infty})-\eta
\geq \phi(10^{\infty})-\eta.
\]
Thus, we may assume for any $k\geq 0$ that the word $10^k 1$ 
does not appear in $\un{t}$. 
In fact, if necessary, we consider suitable shifts of $\un{t}$. 
We use this argument repeatedly below. 
Now we assume that $\ov{1}0$ appears infinitely often in $\un{t}$. 
Then 
\begin{align*}
H(\phi(\un{t}))&\geq \eta-\phi(\ov{1}0 1^{\infty})
=\eta+\phi(10\ov{1}^{\infty})\\
&\geq \eta+\phi(1\ov{1}0^{\infty})
=\eta+\frac{1}{b}-\frac{1}{b^2}\\
&\geq \frac{1}{b}-\eta
=\phi(10^{\infty})-\eta
\end{align*}
by $\eta\geq b^{-2}/2$. We may assume that $\ov{1}0$ does not appear in 
$\un{t}$. In the same way, we may assume that $\ov{1} \ \ov{1}$ does not appear in $\un{t}$. 
Thus, every occurrence of $\ov{1}$ in $\un{t}$ is the beginning of a factor of the form $\ov{1}10^k\ov{1}$ for some $0\leq k\leq k_0$. 
Since $\ov{1}$ occurs infinitely often in $\un{t}$, there exists $0\leq k\leq k_0$ such that $\ov{1}10^k\ov{1}$ occurs infinitely often in $\un{t}$. 
Hence, we get 
\begin{align*}
H(\phi(\un{t}))&\geq \eta-\phi(\ov{1}1 0^k \ov{1}1^{\infty})
=\eta+\phi(1\ov{1}0^k1\ov{1}^{\infty})\\
&\geq \eta+\phi(1\ov{1}0^{\infty})\geq \phi(10^{\infty})-\eta.
\end{align*}
The value $\phi(10^{\infty})-\eta$ is a limit point of 
$\LL(b;\eta)$ because 
\[
H(\phi((10^k)^{\infty}))=\phi((10^k)^{\infty})-\eta
\]
and 
\[
\phi((10^k)^{\infty})-\eta=\frac{b^{-1}}{1-b^{-k-1}}-\eta\searrow \phi(10^{\infty})-\eta.
\]
For the proof of the third statement, assume that $\eta<b^{-2}/2$ and 
$b^{-2}/2-\eta$ is sufficiently small depending on $b$. Observe that 
\begin{align}\label{maximumprop2}
H(\phi((\ov{1}10^k)^{\infty}))=
\max\{\eta-\phi((\ov{1}1 0^k)^{\infty}),\phi((10^k\ov{1})^{\infty})-\eta\}
\end{align}
and that 
\[
\phi((10^k\ov{1})^{\infty})-\eta
<\phi(10^\infty)-\eta.
\]
Using 
\begin{align*}
\lim_{k\to\infty}\left(\eta-\phi((\ov{1}1 0^k)^{\infty})\right)=
\eta+\phi(1\ov{1}0^{\infty})<\frac{1}{b}-\eta
\end{align*}
by $\eta<b^{-2}/2$, we see for any sufficiently large 
$k$ that 
\[
H(\phi((\ov{1}10^k)^{\infty}))<\frac{1}{b}-\eta.
\]
For all sufficiently large $k$, the second term in the maximum in (\ref{maximumprop2}) is the larger one, since it tends to $b^{-1}-\eta$ and the first tends to a smaller value. Thus the maxima approach $b^{-1}-\eta$ strictly from below, giving infinitely many distinct values. 
\end{proof}

\begin{proof}[Proof of Proposition \ref{prop:eta-k}]
Throughout this proof we write $H$ for $H_{\eta_k}$. 
As in the preceding proof, Lemma \ref{lemma:condforthreeletters} allows us to work with ternary words for values below $b^{-1}$. 
Put 
\[
C_k:=\phi(10^{k+1}(\ov{1}10^k)^{\infty})-\eta_k.
\]
We first prove that 
\begin{align}\label{eqn:4-2-5}
[0,C_k]\cap \LL(b;\eta_k)=
\{\eta_k,\eta_k+\phi((1\ov{1}0^k)^{\infty}), 
C_k\}. 
\end{align}
Let 
\[
\ba=
10^{k+1}\ov{1}(10^k\ov{1})^{\alpha_1}
10^{k+1}\ov{1}(10^k\ov{1})^{\alpha_2}\ldots,
\]
where $(\alpha_m)_{m\geq 1}$ 
is a sequence of positive integers with 
$\lim_{m\to \infty}\alpha_m=\infty.$ 
We shall show that 
\begin{align}\label{eqn:4-3}
H\circ\phi(\ba)=C_k\in \LL(b;\eta_k). 
\end{align}
We see by the definition of $\eta_k$ that 
\begin{align}\label{eqn:4-4}
\phi(1 0^k \ov{1} 1 0^{\infty})-\eta_k=
\eta_k-\phi(\ov{1}1 0^k \ov{1} 1 0^{\infty})
=\eta_k+\phi(1\ov{1} 0^k 1 \ov{1} 0^{\infty}). 
\end{align}
For any sequence $\bv\in \{\ov{1}1 0^k,\ov{1} 1 0^{k+1}\}^{\infty}$, 
we have 
\begin{align}
\phi(10^k \bv)-\eta_k
&=
\phi(10^k\ov{1}1 0^{\infty})-\eta_k+O\left(\frac{1}{b^{2k}}\right)
\nonumber\\
&=\phi(10^{k+1}\ov{1}1 0^{\infty})-\eta_k-\frac{(b-1)^2}{b^{k+4}}
+O\left(\frac{1}{b^{2k}}\right)
\nonumber\\
&=
\phi(10^{k+1}(\ov{1}1 0^k)^{\infty})-\eta_k-\frac{(b-1)^2}{b^{k+4}}
+O\left(\frac{1}{b^{2k}}\right)
\nonumber\\
&=C_k-\frac{(b-1)^2}{b^{k+4}}
+O\left(\frac{1}{b^{2k}}\right)<C_k-\frac{(b-2)^2}{b^{k+4}}
\label{eqn:4-5}
\end{align}
for all sufficiently large $k$. 
These estimates are uniform in the tail, since agreement on the first $2k$ digits bounds the difference of the $\phi$-values by $2b^{-2k}/(b-1)$. 
Next, we denote an arbitrary element of 
$\{\ov{1}1 0^k,\ov{1} 1 0^{k+1}\}^{\infty}$
by 
\[\un{t}=\ov{1}1 0^{\beta_1}\ov{1}1 0^{\beta_2}\ov{1}1 0^{\beta_3}\ldots,\]
where $\un{\beta}=(\beta_m)_{m\geq 1}\in \{k,k+1\}^{\infty}$. 
We get by (\ref{eqn:4-4}) that 
\begin{align}
\eta_k-\phi(\un{t})&=\eta_k+
\phi(1\ov{1} 0^{\beta_1}1\ov{1} 0^{\beta_2}1\ov{1} 0^{\beta_3}\ldots)
\nonumber\\
&\leq \eta_k+
\phi(1\ov{1} 0^{k}1\ov{1} 0^{\beta_2}1\ov{1} 0^{\beta_3}\ldots)
\nonumber\\
&=\eta_k+\phi(1\ov{1} 0^{k}1\ov{1} 0^{\infty})
+O\left(\frac{1}{b^{2k}}\right)
\nonumber\\
&=
\phi(1 0^k \ov{1} 1 0^{\infty})-\eta_k
+O\left(\frac{1}{b^{2k}}\right).\nonumber
\end{align}
In the same way as in the proof of (\ref{eqn:4-5}), we obtain 
\begin{align}
\eta_k-\phi(\un{t})
<C_k-\frac{(b-2)^2}{b^{k+4}}
\label{eqn:4-6}
\end{align}
for any sufficiently large $k$. 
Moreover, since $\lim_{m\to\infty}\alpha_m=\infty$, we get 
\begin{align}
    &\lim_{m\to\infty}
    \phi(
    10^{k+1}\ov{1}(10^k\ov{1})^{\alpha_{m}}
    10^{k+1}\ov{1}(10^k\ov{1})^{\alpha_{m+1}}
    10^{k+1}\ov{1}(10^k\ov{1})^{\alpha_{m+2}}\ldots)
    -\eta_k\nonumber\\
    &=
    \phi(
    10^{k+1}\ov{1}(10^k\ov{1})^{\infty}
    )
    -\eta_k
    =C_k.\label{eqn:alpha_new}
\end{align}
Combining (\ref{eqn:4-5}), (\ref{eqn:4-6}) and (\ref{eqn:alpha_new}), and the estimate for words starting with zero, 
we obtain (\ref{eqn:4-3}). \par
Note that for any $\un{t}=(t_n)_{n\geq 1}\in \{\ov{1},0,1\}^{*}\{0\}^{\infty}$, 
we have $H\circ \phi (\un{t})=\eta_k$. 
Let $\un{t}=(t_n)_{n\geq 1}\in \{\ov{1},0,1\}^{\infty}
\backslash \{\ov{1},0,1\}^{*}\{0\}^{\infty}$. 
Assume that 
\begin{align}
    \label{eqn:assumptionxxxx}
    H\circ \phi (\un{t})<C_k.
\end{align}
For the proof of (\ref{eqn:4-2-5}), it suffices to show 
\begin{align}\label{eqn:4-6-5}
H\circ \phi (\un{t})=\eta_k+\phi((1\ov{1}0^k)^{\infty}).
\end{align}
If $10^{\ell}$ occurs in $\un{t}$ for every $\ell\geq 1$, then we have a contradiction because $\phi(10^{\infty})-\eta_k>C_k.$
Thus, there exists $\ell\geq 1$ such that 
$10^{\ell}$ does not appear in $\un{t}$. 
For any $0\leq j\leq -1+\ell$, we see that $10^j 1$ occurs at most finitely many times in $\un{t}$ because $\phi(10^j1\ov{1}^{\infty})-\eta_k>\phi(10^\infty)-\eta_k>C_k$. 
Thus, we may assume that $10^j 1$ does not occur in $\un{t}$ for each $j=0,1,\ldots,-1+\ell$. 
Suppose that $\ov{1}0$ appears infinitely many times in $\un{t}$. 
Put $\wi{b}:=\lfloor b/2\rfloor$.
Combining the estimate  
\begin{align*}
&-\phi(\ov{1}0 1^{\infty})-\phi(1\ov{1} 0^k 1 \ov{1} 0^{\infty})\\
&=
\phi(10 \ov{1}^{\infty})+\phi(\ov{1}1 0^k \ov{1} 1 0^{\infty})
>\phi(00 \wi{b} 0^{\infty})=\frac{\wi{b}}{b^3}
\end{align*}
with (\ref{eqn:4-4}) and (\ref{eqn:4-5}), we obtain 
\begin{align*}
H\circ \phi (\un{t})&\geq \eta_k-\phi(\ov{1}0 1^{\infty})\\
&>\eta_k+\phi(1\ov{1} 0^k 1 \ov{1} 0^{\infty})+\frac{\wi{b}}{b^3}\\
&=\phi(1 0^k \ov{1} 1 0^{\infty})-\eta_k+\frac{\wi{b}}{b^3}\\
&=\phi(1 0^{k+1} (\ov{1} 1 0^k)^{\infty})-\eta_k+O\left(\frac{1}{b^k}\right)+\frac{\wi{b}}{b^3}\\
&=C_k+O\left(\frac{1}{b^k}\right)+\frac{\wi{b}}{b^3}>C_k
\end{align*}
for any sufficiently large $k$, which gives a contradiction. 
Thus, we may assume that 
$\ov{1}0$ does not occur in $\un{t}$. 
Similarly, we may suppose that 
$\ov{1} \ \ov{1}$ does not occur in $\un{t}$. 
In particular, 1 occurs infinitely many times in $\un{t}$. Since $10^{\ell}$ and $11,101,\ldots,10^{-1+\ell}1$ are forbidden in $\un{t}$, we see that $\ov{1}$ appears infinitely many times in $\un{t}$. 
Moreover, we may suppose that $\un{t}$ is a concatenation of words 
of the form $\ov{1}10^j$, where $0\leq j\leq -1+\ell$. Let us denote 
\[
\un{t}=:\ov{1}10^{j_1}\ov{1}10^{j_2}\ov{1}10^{j_3}\ldots,
\]
where $0\leq j_m\leq -1+\ell$ for any $m\geq 1$. 
We now verify for any sufficiently large $m$ that $j_m\geq k$. 
Suppose, to the contrary, that there exist infinitely many $m$ such that 
$j_m\leq k-1$. 
Observe that  
\begin{align*}
C_k&<-\eta_k+\phi(10^{k+1}\ov{1} 10^{\infty})
=-\eta_k+\phi(10^{k}\ov{1} 10^{\infty})+\frac{(b-1)^2}{b^{k+4}}.
\end{align*}
On the other hand, we obtain 
\begin{align*}
&\eta_k-\phi(\ov{1}10^{j_m}\ov{1}10^{j_{m+1}}\ov{1}10^{j_{m+2}}\ldots)
\\
&=
\eta_k+\phi(1\ov{1}0^{j_m}1\ov{1}0^{j_{m+1}}1\ov{1}0^{j_{m+2}}\ldots)
\\
&\geq 
\eta_k+\phi(1\ov{1}0^{k-1}1\ov{1}0^{j_{m+1}}1\ov{1}0^{j_{m+2}}\ldots)
\\
&>
\eta_k+\phi(1\ov{1}0^{k-1}1\ov{1}0^{\infty})
\\
&=\eta_k+\phi(1\ov{1}0^{k}1\ov{1}0^{\infty})+\frac{(b-1)^2}{b^{k+4}}
\\
&=
-\eta_k+\phi(1 0^k \ov{1} 1 0^{\infty})
+\frac{(b-1)^2}{b^{k+4}}>C_k.
\end{align*}
Since the last lower bound is independent of $m$ and is strictly greater than $C_k$, we obtain 
\begin{align*}
H\circ\phi(\un{t})&>C_k.
\end{align*}
After discarding a finite prefix, we may assume that $j_m\geq k$ for every $m$. \par
Suppose that there exist infinitely many positive
integers $m$ such that $j_m\geq k+1$.
For each such $m$, we have
\begin{align*}
10^{j_m}\ov{1}10^{j_{m+1}}\ov{1}
10^{j_{m+2}}\ov{1}\ldots
\geq_{lex}
10^{k+1}(\ov{1}10^k)^\infty,
\end{align*}
and so 
\begin{align}\label{eqn:lower_rm}
    \phi(
    10^{j_m}\ov{1}10^{j_{m+1}}\ov{1}
    10^{j_{m+2}}\ov{1}\ldots
    )-\eta_k
    \geq 
    \phi(
    10^{k+1}(\ov{1}10^k)^\infty
    )-\eta_k
    =C_k.
\end{align}
Indeed, at the first gap longer than the
corresponding gap on the right-hand side,
the digit on the left-hand side is $0$,
whereas that on the right-hand side is $\ov{1}$.
If there is no such gap, the two sequences coincide.
Consequently,
\begin{align*}
H\circ\phi(\un{t})
\geq
C_k,
\end{align*}
which contradicts (\ref{eqn:assumptionxxxx}).
Thus, $j_m=k$ for all sufficiently large $m$. 
After a shift, $\un{t}=(\ov{1}10^k)^{\infty}$. 
Its orbit maximum is attained at a nonzero digit. 
To compute the two candidates, observe that 
\begin{align*}
&\eta_k+\phi((1\ov{1}0^k)^\infty)
-\big(\phi((10^k\ov{1})^\infty)-\eta_k\big)\\
&=2\eta_k+\frac{b^{-1}-b^{-2}}{1-b^{-k-2}}
-\frac{b^{-1}-b^{-k-2}}{1-b^{-k-2}}
=\frac{b^{-2k-4}-b^{-2k-6}}{1-b^{-k-2}}>0.
\end{align*}
Hence, using (\ref{eqn:4-6}), we obtain
\[
H\circ\phi(\un{t})
=\eta_k+\phi((1\ov{1}0^k)^\infty)<C_k,
\]
where the negative initial digit gives the maximum. 
This proves (\ref{eqn:4-6-5}). 
The periodic word just considered also realizes the middle value in  (\ref{eqn:4-2-5}), proving that equality. \par
Let $\ell\geq 0$. 
In the periodic word defining $\rho_{\ell}^{(k)}$, the gap of length $k+1$ recurs after $\ell$ gaps of length $k$. 
Thus the comparison in (\ref{eqn:lower_rm}) is strict at the start of the long gap, giving $\rho_{\ell}^{(k)}>C_k$. 
All other starting positions within the displayed period give smaller distances by (\ref{eqn:4-5}), (\ref{eqn:4-6}) and the bound for an initial zero. Hence  
\begin{align*}
    H\circ\phi\big((\ov{1}10^{k+1}(\ov{1}10^k)^{\ell})^{\infty}\big)
    =
    \phi\big((10^{k+1}\ov{1}(10^k\ov{1})^{\ell})^{\infty}\big)-\eta_k
    =\rho_{\ell}^{(k)}\in \LL(b;\eta_k),
\end{align*}
which proves (\ref{eqn:4-1}). 
The growing common prefix gives $\rho_{\ell}^{(k)}\to C_k$ as $\ell\to\infty$. 
Thus $C_k$ is an accumulation point and (\ref{eqn:4-2-5}) excludes any smaller one. 
This proves (\ref{eqn:4-0-2}), (\ref{eqn:4-0-5}) and (\ref{eqn:4-2}).
\end{proof}

\section{Proof of the phase transition theorem}\label{sec:pro_after}
\subsection{Proof of Proposition \ref{prop:newrel}}
\begin{proof}[Proof of Proposition \ref{prop:newrel}]
    (\ref{eqn:newrel}) holds when $n=0,1$. By induction, we can check for any $m\geq 2$ that $A^{(m)}$ has the form 
    \begin{align}\label{eqn:subrel}
        A^{(m)}=\begin{cases}
            v_m2 v_m 11,\mbox{ where }v_m2=A^{(m-1)} & \mbox{if $m$ is even}, \\
            v_m11 v_m 2,\mbox{ where }v_m11=A^{(m-1)} & \mbox{if $m$ is odd}.
        \end{cases}
    \end{align}
    Indeed, the induction starts with $v_2=\emptyset$, and the induction step follows by taking $v_{m+1}=\tau(v_m)2$. 
    We take an integer $n$ with $n\geq 2$. First we consider the case where $n$ is even. Combining $A^{(n-1)}=v_n 2$ and (\ref{eqn:subrel}), we have 
    $A^{(n)}=\tau(A^{(n-1)})=\tau(v_n)211$ and 
    \[
    W^{(n)}=\pi(A^{(n)}A^{(n)})=\pi(\tau(v_n)211\tau(v_n)211)=:Z_n1\ov{1}.
    \]
    Moreover, using (\ref{eqn:subrel}), we get 
    \begin{align*}
        A^{(n+1)}=\tau(A^{(n)})=\tau(v_n 2 v_n 11)=\tau(v_n)211\tau(v_n)22, 
    \end{align*}
    and 
    \[U^{(n+1)}=\pi(\tau(v_n)211\tau(v_n)22)=Z_n 10=W^{(n)+},\]
    which implies (\ref{eqn:newrel}). We can check the case where $n$ is odd as follows: 
    \begin{align*}
        W^{(n)}&=\pi(\tau(v_n)22\tau(v_n)22)=:Z_n\ov{1}0,\\
        U^{(n+1)}&=\pi(\tau(v_n)22\tau(v_n)211)=:Z_n\ov{1}1=W^{(n)+}.
    \end{align*}
\end{proof}

Throughout the remainder of Section \ref{sec:pro_after} assume $b\geq 10$ and $|\delta|\leq \delta_0$. 
Write $\rho(j):=\rho(\delta;j)$ and $p_k:=p_k(\delta)$ for simplicity. 
\subsection{Preliminaries on symbolic spaces}
Fix a positive integer $k$. Since 
\[
0\leq p_k\leq \left(
    \frac{1}{3b-3}+\frac{b-9}{12b(b-1)}
\right)\cdot \frac{1}{b^3}<\frac{1}{b^3},
\]
Lemma \ref{lemma:condforthreeletters} applies to every $\xi$ satisfying $H_{p_k}(\xi)\leq b^{-1}$. 
We define the lexicographical order $>_{lex}$ on $\{\ov{1},0,1\}^{\infty}$, namely, 
for any different 
$\un{t^{(j)}}=(t^{(j)}_n)_{n\geq 1} \in\{\ov{1},0,1\}^{\infty}$ ($j=1,2$), 
we write 
$\un{t^{(1)}}>_{lex} \un{t^{(2)}}$ if $t^{(1)}_m>t^{(2)}_m$, where 
\[m=\min\{n\geq 1\mid t^{(1)}_n\ne t^{(2)}_n\}.\]
We also define the lexicographical order $<_{lex}$ on $\{\ov{1},0,1\}^{\ell}$ for any 
$\ell \geq 1$.  
Recall that $|U^{(k)}|=2^k$. Set 
\begin{align*}
\CC_1
&:=
\{
\un{t}\in\{\ov{1},0,1\}^{\infty}\mid 
\ov{U^{(k)}}U^{(k)}\leq_{lex} \un{t}[1,2^{k+1}]\leq_{lex} 
U^{(k)}\ov{U^{(k)}}=W^{(k)}
\}
, \\
\CC_2
&:=
\{
\un{t}\in\{\ov{1},0,1\}^{\infty}\mid 
(\ov{U^{(k)}}U^{(k)})^{\infty}\leq_{lex} \un{t}\leq_{lex} 
(U^{(k)}\ov{U^{(k)}})^{\infty}=(W^{(k)})^{\infty}
\}.
\end{align*}
Then we see $\CC_2\subset \CC_1.$
Moreover, put 
\begin{align*}
\SSS_j:=
\{
\un{t}\in\{\ov{1},0,1\}^{\infty}\mid 
\sigma^{n}(\un{t})\in \CC_j
\mbox{ for any }n\geq 0
\}
\end{align*}
for $j=1,2$, where $\SSS_2\subset \SSS_1$. 
The following properties are closely related to
the shift-boundedness of finite sequences studied
by Nilsson \cite[Section 11, in particular
Lemma 11.13]{nil}.
See also the proof of Theorem 3.1 in
\cite{Ak-Ka:21}.
For completeness, we give a direct proof
in our notation.
\begin{enumerate}
\item Let $j,\ell$ be nonnegative integers. Then 
\begin{align}
    \label{eqn:qqqq}
    (\ov{W^{(j)}})^{\infty}\leq_{lex} \sigma^{\ell} \left((W^{(j)})^{\infty}\right), \ \sigma^{\ell} \left((\ov{W^{(j)}})^{\infty}\right) \leq_{lex} (W^{(j)})^{\infty}.
\end{align}
\item 
Let $j$ be a nonnegative integer. Then 
\begin{align}\label{eqn:rrrr}
\sup\left\{\left. \sigma^{n}\left(
(W^{(j)})^{\infty}
\right) 
\ \right| \ n\geq 0 \right\}
=
(W^{(j)})^{\infty}
=
\limsup_{n\to\infty}
\sigma^{n}\left(
(W^{(j)})^{\infty}
\right),
\end{align}
where sup and limit sup are taken with respect to the lexicographical order. In particular, 
$(W^{(j)})^{\infty}$ is a sup word and a limsup word with respect to the lexicographical order. 
\end{enumerate}
\begin{proof}
    We verify (\ref{eqn:qqqq}) and (\ref{eqn:rrrr}) by induction on $j\geq 0$. The case $j=0$ is immediate. 
    Assume both assertions hold for $j$. 
Write $V=W^{(j)}$ and $N=|V|$.
The least period of $V^\infty$ is $N$: it divides the power of two $N$
and cannot divide $N/2$, since a half-period shift changes the sign.
By the induction hypothesis, for $0<m<N$,
\[
 \ov{V}[1,N-m]\leq_{\rm lex} V[m+1,N]<_{\rm lex}V[1,N-m].
\]
Equality on the right would give a rotation at least as large as $V$,
since $V[1,m]\geq_{\rm lex} V[N-m+1,N]$, contradicting maximality
and the least period. Increasing the last digit gives 
$\ov{V}[1,N-m]<_{\rm lex} V^{+}[m+1,N]\leq_{\rm lex}V[1,N-m]$, and so 
\[
 \ov{V}<_{\rm lex} V^{+}[m+1,N]\ov{V}[1,m]\leq_{\rm lex} V,
\]
where $\ov{V}[1,m]\leq_{\rm lex}V[N-m+1,N]$ by the induction hypothesis.
By (\ref{eqn:newrel}), $W^{(j+1)}=V^{+}\ov{V^{+}}$. 
Since $V^{+}$ and $V$ agree on their first $N-1$ digits, 
every length-$N$ window starting
strictly inside either half is of the displayed form or its negative. 
These windows lie between $\ov{V}$ and $V$, strictly inside the interval with end points $\ov{V^{+}}$ and $V^{+}$. 
Thus the rotations beginning at the two half boundaries are the unique
largest and smallest rotations modulo the period, proving (\ref{eqn:qqqq}) and (\ref{eqn:rrrr}).
\end{proof}
\begin{lem}\label{lem:a-2-1}
\[\SSS_1=\SSS_2.\]
\end{lem}
\begin{proof}
The proof is based on the method in \cite{nil}. 
Since $\SSS_2\subset \SSS_1$, it suffices to prove the reverse inclusion. 
Let $\un{t}\in \SSS_1$ and suppose, to the contrary, that $\un{t}\not\in \SSS_2$. Then there exists $m\geq 0$ 
satisfying $\sigma^m(\un{t})>_{lex}(U^{(k)}\ov{U^{(k)}})^{\infty}$ or 
$\sigma^m(\un{t})<_{lex}(\ov{U^{(k)}}U^{(k)})^{\infty}$. 
Let $\sigma^m(\un{t})=:\un{t'}=(t_j')_{j\geq 1}$. \par
First, we consider the case where  
$\sigma^m(\un{t})>_{lex}(U^{(k)}\ov{U^{(k)}})^{\infty}$.
Put $(U^{(k)}\ov{U^{(k)}})^{\infty}=:(a_j)_{j\geq 1}$ and 
\[
c:=\min \{j\geq 1\mid t_j'\ne a_j\},
\]
where $t_c'>a_c$. 
Then $c$ is uniquely represented as 
$c=2^{k+1}q+r$, where 
$q\geq 0$ and $1\leq r\leq 2^{k+1}$. 
We get 
\[
U^{(k)}\ov{U^{(k)}}<_{lex}\sigma^{2^{k+1}q}(\un{t'})[1,2^{k+1}]=\sigma^{m+2^{k+1}q}(\un{t})[1,2^{k+1}]
\] 
and so 
$\sigma^{m+2^{k+1}q}(\un{t})\not\in \CC_1$, which contradicts 
$\un{t}\in \SSS_1$. \par
Next, we consider the case where 
$\sigma^m(\un{t})<_{lex}(\ov{U^{(k)}}U^{(k)})^{\infty}$.
Put $(\ov{U^{(k)}}U^{(k)})^{\infty}=:(a_j')_{j\geq 1}$ and 
\[
d:=\min \{j\geq 1\mid t_j'\ne a_j'\},
\]
where $t_d'<a_d'$. 
Then $d$ is uniquely represented as 
$d=2^{k+1}q'+r'$, where 
$q'\geq 0$ and $1\leq r' \leq 2^{k+1}$. 
We get 
\[\ov{U^{(k)}}U^{(k)} >_{lex} 
\sigma^{2^{k+1}q'}(\un{t'})[1,2^{k+1}]=\sigma^{m+2^{k+1}q'}(\un{t})[1,2^{k+1}]
\] 
and so 
$\sigma^{m+2^{k+1}q'}(\un{t})\not\in \CC_1$, which contradicts 
$\un{t}\in \SSS_1$. 
\end{proof}
\begin{rem}\label{rem:a-2-1}
The minimal period of $(W^{(k)})^{\infty}$ is $2^{k+1}$ by 
$U^{(k)}\ne \ov{U^{(k)}}$. 
\end{rem}
\subsection{An order for selected values of $\eta$} 
Let $\un{t^{(j)}}\in \{\ov{1},0,1\}^{\infty}$ ($j=1,2$) 
be different sequences. 
We define $\un{t^{(1)}} <_{\eta} \un{t^{(2)}}$ if 
\begin{align*}
|\phi(\un{t^{(1)}})-\eta |<|\phi(\un{t^{(2)}})-\eta |. 
\end{align*}
For any $v\in \{\ov{1},0,1\}^{+}$ with length $\ell$, put 
\[
[v]:=\{\un{t}\in \{\ov{1},0,1\}^{\infty}\mid \un{t}[1,\ell]=v\}.
\]
Let $v,w\in \{\ov{1},0,1\}^{+}$. We write $[v]<_{\eta}[w]$ if 
for any $\un{t}\in [v]$ and $\un{s}\in [w]$, we have 
$\un{t}<_{\eta} \un{s}$. 
In the following lemma, we take 
$\eta=\rho(\ell)$ for some positive integer $\ell$. 
Recall that $|\delta|\le \delta_0$. 
\begin{lem}\label{lem:a-2-2}
(1) Let $\un{t}\in \{\ov{1},0,1\}^{\infty}$. 
If $\un{t}\leq_{lex}0^{\ell+1} 1^{\infty}$, then $\phi(\un{t})<\rho(\ell)$. 
On the other hand, if 
$\un{t}>_{lex}0^{\ell+1} 1^{\infty}$, then $\phi(\un{t})>\rho(\ell)$. \\
(2) Let $v\in \{\ov{1},0,1\}^{\ell+1}$ with $0^{\ell+1}<_{lex} v$. 
Then we have $[v]<_{\rho(\ell)} [\ov{v}]$. \\
(3) Let $v\in \{\ov{1},0,1\}^{\ell+1}$ with 
$0^{\ell+1}\leq_{lex} v<_{lex} 1^{\ell+1}$. 
Then we have $[\ov{v}]<_{\rho(\ell)} [\su(v)]$, where 
\[
\su(v)=\min \{w\in \{\ov{1},0,1\}^{\ell+1}\mid w>_{lex} v\}. 
\]
\end{lem}
For example, when $\ell=1$, we have the following: 
\begin{align*}
[00]&<_{\rho(1)}[01]<_{\rho(1)}
[0\ov{1}]<_{\rho(1)}
[1\ov{1}]<_{\rho(1)}
[\ov{1}1]\\
&<_{\rho(1)}[10]<_{\rho(1)}
[\ov{1}0]<_{\rho(1)}
[11]<_{\rho(1)}
[\ov{1}\hspace{0.3mm}\ov{1}].
\end{align*}
More generally, we have 
\begin{align*}
[0^{\ell+1}]&<_{\rho(\ell)}[0^{\ell}1]
<_{\rho(\ell)}[0^{\ell}\ov{1}]
<_{\rho(\ell)}[0^{\ell-1}1\ov{1}]
<_{\rho(\ell)}[0^{\ell-1}\ov{1}1]\\
&
<_{\rho(\ell)} \ldots <_{\rho(\ell)}[1^{\ell} 0]
<_{\rho(\ell)}[\ov{1}^{\ell} 0]
<_{\rho(\ell)}[1^{\ell+1} ]
<_{\rho(\ell)}[\ov{1}^{\ell+1} ].
\end{align*}
\begin{proof}
(1) First suppose that $\un{t}\leq_{lex}0^{\ell+1} 1^{\infty}$. 
Then we see 
\begin{align*}
\phi(\un{t})\leq \frac1{b(b-1)}\cdot \frac{1}{b^{\ell}}
<\left(\frac13\cdot \frac1{b-1}+\delta\right)\cdot \frac{1}{b^{\ell}}=\rho(\ell).
\end{align*}
Next, suppose that $\un{t}>_{lex}0^{\ell+1} 1^{\infty}$, and so 
$\un{t}\geq_{lex}0^{\ell}1 \ov{1}^{\infty}$. 
Thus, we get 
\begin{align*}
    \phi(\un{t})
    &\geq
    \frac1{b^{1+\ell}}-\sum_{j=2+\ell}^{\infty}\frac1{b^j}=\frac{b-2}b\cdot\frac{1}{b-1}\cdot\frac{1}{b^{\ell}}\\
    &\geq \frac{4}{5}\cdot\frac{1}{b-1}\cdot\frac{1}{b^{\ell}}
    >\left(\frac13\cdot \frac1{b-1}+\delta\right)\cdot \frac{1}{b^{\ell}}=\rho(\ell).
\end{align*}
(2) For any $v=v_1v_2\ldots v_m\in \{\ov{1},0,1\}^{+}$, put 
\[\phi(v):=\phi(v0^{\infty})=\sum_{j=1}^m{v_j}{b^{-j}}\]
and
\[
D_{\rho(\ell)}([v]):=\{|\phi(\un{t})-\rho(\ell)|\mid \un{t}\in [v]\}.
\]
In particular, let $v\in \{\ov{1},0,1\}^{\ell+1}$ with 
$v\geq_{lex} 0^{\ell+1}$. 
Since $\un{t}\leq_{lex} 0^{\ell+1} 1^{\infty}$ for any $\un{t}\in [\ov{v}]$, we 
see by the first statement of Lemma \ref{lem:a-2-2} 
that 
\begin{align}
    \label{eqn:abs_a}
    |\phi(\un{t})-\rho(\ell)|=\rho(\ell)-\phi(\un{t}),
\end{align}
and so 
\begin{align*}
\min D_{\rho(\ell)}([\ov{v}])
&=
\rho(\ell)-\phi(\ov{v}1^{\infty})
=
\phi(v)+\rho(\ell)-\frac1{b(b-1)} \cdot \frac1{b^{\ell}}, 
\\
\max D_{\rho(\ell)}([\ov{v}])
&=
\rho(\ell)-\phi(\ov{v}\ov{1}^{\infty})
=
\phi(v)+\rho(\ell)+\frac1{b(b-1)} \cdot \frac1{b^{\ell}}. 
\end{align*}
Similarly, if $v>_{lex} 0^{\ell+1}$, then we get by the first statement of Lemma \ref{lem:a-2-2} that 
\begin{align}
    \label{eqn:abs_b}
    |\phi(\un{t})-\rho(\ell)|=\phi(\un{t})-\rho(\ell),
\end{align}
and so 
\begin{align*}
\min D_{\rho(\ell)}([v])
&=
\phi(v\ov{1}^{\infty})-\rho(\ell)
=
\phi(v)-\rho(\ell)-\frac1{b(b-1)} \cdot \frac1{b^{\ell}}, 
\\
\max D_{\rho(\ell)}([v])
&=
\phi(v1^{\infty})-\rho(\ell)
=
\phi(v)-\rho(\ell)+\frac1{b(b-1)} \cdot \frac1{b^{\ell}}
\end{align*}
because 
$\un{t}>_{lex} 0^{\ell+1} 1^{\infty}$ for any $\un{t}\in [v]$. 
Thus, we obtain 
\begin{align*}
\min D_{\rho(\ell)}([\ov{v}])-\max D_{\rho(\ell)}([v])
&=2\rho(\ell)-2\cdot\frac{1}{b}\cdot\frac{1}{b-1}\cdot\frac{1}{b^{\ell}}>0,
\end{align*}
and so $[v]<_{\rho(\ell)} [\ov{v}]$. \\
(3) Let $v\in \{\ov{1},0,1\}^{\ell+1}$ with 
$0^{\ell+1}\leq_{lex} v<_{lex} 1^{\ell+1}$. By the calculation in 
the second statement of Lemma \ref{lem:a-2-2}, we see by $\su(v)>_{lex} 0^{\ell+1}$ that 
\begin{align*}
\min D_{\rho(\ell)}([\su(v)])
&=
\phi(\su(v))-\rho(\ell)-\frac1{b(b-1)} \cdot \frac1{b^{\ell}}\\
&
\geq 
\frac{1}{b^{\ell+1}}
+\phi(v)-\rho(\ell)-\frac1{b(b-1)} \cdot \frac1{b^{\ell}}.
\end{align*}
Hence, we obtain by $b\geq 10$ that 
\begin{align*}
    &\min D_{\rho(\ell)}([\su(v)])-\max D_{\rho(\ell)}([\ov{v}])\\
    &\geq \frac{1}{b^{1+\ell}}-2\rho(\ell)-\frac{2}{b(b-1)}\cdot\frac{1}{b^{\ell}}\\
    &=\left(
    \frac{b-9}{3b(b-1)}-2\delta
    \right)\frac{1}{b^{\ell}}
    \geq
    \left(
    \frac{b-9}{3b(b-1)}-2\delta_0
    \right)\frac{1}{b^{\ell}}>0
\end{align*}
and so $[\ov{v}]<_{\rho(\ell)} [\su(v)]$.
\end{proof}
\begin{cor}\label{cor:a-2-1}
(1) For any $v,w\in \{\ov{1},0,1\}^{\ell+1}$ with $v\ne w$, we have 
$[v]<_{\rho(\ell)}[w]$ or $[w]<_{\rho(\ell)}[v]$.\\
(2) Let $v\in \{\ov{1},0,1\}^{\ell+1}$ with $v>_{lex} 0^{\ell+1}$. 
Let $w,w'\in \{\ov{1},0,1\}^{+}$ with $|w|=|w'|$ and $w<_{lex} w'$. 
Then $[vw]<_{\rho(\ell)}[vw']$.\\
(3) Let $v\in \{\ov{1},0,1\}^{\ell+1}$ with $v\leq_{lex} 0^{\ell+1}$. 
Let $w,w'\in \{\ov{1},0,1\}^{+}$ with $|w|=|w'|$ and $w<_{lex} w'$. 
Then $[vw']<_{\rho(\ell)}[vw]$.\\
(4) Let $m\geq \ell+1$ and 
$v,w\in \{\ov{1},0,1\}^{m}$ with $v\ne w$. Then 
$[v]<_{\rho(\ell)}[w]$ or $[w]<_{\rho(\ell)}[v]$.\\
(5) $\leq_{\rho(\ell)}$ is a total order on $\{\ov{1},0,1\}^{\infty}$.
\end{cor}
\begin{proof}
Corollary \ref{cor:a-2-1} follows from Lemma \ref{lem:a-2-2}. 
In particular, the second and third statements of 
Corollary \ref{cor:a-2-1} follow from (\ref{eqn:abs_b}) and (\ref{eqn:abs_a}), respectively. 
The fourth statement of Corollary \ref{cor:a-2-1} follows from the first, second and third statements, which implies the fifth statement. 
\end{proof}
Let $m\geq \ell+1$ and 
$v,w\in \{\ov{1},0,1\}^{m}$ with $v\ne w$. We write 
$v<_{\rho(\ell)} w$ if $[v]<_{\rho(\ell)}[w]$. 
For instance, let $v,w\in \{\ov{1},0,1\}^{\ell+1}$ 
with $0^{\ell+1}\leq_{lex} v<_{lex} w$. 
Then Lemma \ref{lem:a-2-2} implies that 
\[
v\leq_{\rho(\ell)} \ov{v} <_{\rho(\ell)} w <_{\rho(\ell)} \ov{w},
\]
where equality in the first inequality holds only if $v=0^{\ell+1}.$
\subsection{Completion of the proof of Theorem \ref{thm:2}}
In what follows, we consider the case where $\ell=-1+2^{k+1}$ for 
some $k\geq 1$, and so $\rho(\ell)=p_k$. 
In the rest of this subsection, we put 
$W:=W^{(k)}, U:=U^{(k)}, W^{+}:=W^{(k)+}, 
\ov{U}^{+}:=\ov{U^{(k)}}^{+}$ for simplicity, where $|W|=|W^{+}|=2^{k+1}=\ell+1$. 
We note that $\ov{W}=\ov{U}U$. 
In what follows, we take the supremum and limit supremum of sequences with respect to $<_{p_k}$ unless otherwise specified.  
By Corollary \ref{cor:a-2-1}, the continuous map $x\mapsto |\phi(x)-p_k|$ is injective. 
Its image is compact, so suprema and limsups of sequences in the image belong to the image and correspond to unique words. 
Set 
\begin{align*}
\F&:=\{v\in \{\ov{1},0,1\}^{|W|}\mid v\leq_{p_k} \ov{W}\},
\\
\F^{+}&:=\{v\in \{\ov{1},0,1\}^{|W|}\mid v\leq_{p_k} W^{+}\}.
\end{align*}
Moreover, put 
\begin{align*}
\T&:=\{\un{t}\in \{\ov{1},0,1\}^{\infty}\mid 
\sigma^m(\un{t})[1,|W|]\in \F
\mbox{ for any }m\geq 0\},
\\
\T^{+}&:=\{\un{t}\in \{\ov{1},0,1\}^{\infty}\mid 
\sigma^m(\un{t})[1,|W|]\in \F^{+}
\mbox{ for any }m\geq 0\}.
\end{align*}
Note that 
\[
W<_{p_k} \ov{W} <_{p_k} W^{+} <_{p_k} \ov{W^{+}}. 
\]
Lemma \ref{lem:a-2-2} and Corollary \ref{cor:a-2-1} imply that 
\begin{align*}
\F&=\{v\in \{\ov{1},0,1\}^{|W|}\mid \ov{W}\leq_{lex}v\leq_{lex} W\},
\\
\F^{+}&=\{v\in \{\ov{1},0,1\}^{|W|}\mid \ov{W}\leq_{lex}v\leq_{lex} W^{+}\}.
\end{align*}
Put 
\begin{align*}
    \Xi&:=\{H_{p_k}(\phi(x))\mid x\in \T\}, \\
    \Xi'&:=\{p_k\}\cup\left\{\left. p_k+\phi\left((W^{(j)})^{\infty}\right) \ \right| \ j=0,1,\ldots,k \right\},\\
    D&:=\phi\big(W^{+}(\ov{W})^{\infty}\big)-p_k.
\end{align*}
Since $k\geq 1$, $W^{+}$ begins with $10\ov{1}$ by (\ref{eqn:newrel}). 
Thus $0<D<b^{-1}$. 
We claim that 
\begin{align}\label{set:discrete}
    \Xi= \Xi'
\end{align}
and 
\begin{align}\label{leqD}
    \Xi\subset  [0,D).
\end{align} 
First, we show that $\Xi\subset \Xi'$. Suppose that $x\in \T$. 
Note by Lemma \ref{lem:a-2-1} that $x\in \SSS_1=\SSS_2$. 
Thus, putting 
\[
h_0:=H_0(\phi(x))=\limsup_{n\to\infty}|\phi(\sigma^n x)|,
\]
we see 
\begin{align*}
    h_0\leq \phi(W^{\infty})<g(0),
\end{align*}
where the strict inequality follows from Theorem \ref{thm:1}. 
Since 
\[\phi\left((W^{(j)})^{\infty}\right)<\phi\left((W^{(j')})^{\infty}\right)\]
by (\ref{eqn:newrel}) for any integers $j,j'$ with $0\leq j<j'$, we get by Theorem \ref{thm:1} that 
\[h_0\in \{0\}\cup\left\{\left. \phi\left((W^{(j)})^{\infty}\right) \ \right| \ j=0,1,\ldots,k \right\}.\]
If $h_0=0$, then $\phi(\sigma^n x)\to 0$ as $n\to\infty$, so $H_{p_k}(\phi(x))=p_k$. 
Otherwise, write $X_j=(W^{(j)})^{\infty}$ with $\phi(X_j)=h_0$. 
Choose a subsequence of shifts along which the absolute values tend to $h_0$. 
By compactness, continuity, and injectivity of $\phi$, a further subsequence converges to $X_j$ or $\ov{X_j}$. 
A shift by $2^j$ interchanges the two, so both occur as subsequential limits. 
The negative limit gives $H_{p_k}(\phi(x))\geq p_k+h_0$, and the triangle inequality yields the reverse bound. 
Hence $H_{p_k}(\phi(x))\in \Xi'$. 

Next, we show $\Xi'\subset \Xi$ and (\ref{leqD}). $H_{p_k}(\phi(0^\infty))=p_k<D$. For $0\leq j\leq k$, (\ref{eqn:qqqq}) and
$(W^{(j)})^{\infty}\leq_{\rm lex} (W^{(k)})^{\infty}$ imply $(W^{(j)})^{\infty}\in\T$. The half-period shift gives
$H_{p_k}(\phi((W^{(j)})^{\infty}))=H_{p_k}(\phi((\ov{W^{(j)}})^{\infty}))=p_k+\phi((W^{(j)})^{\infty})$. All these values are strictly
below $D$, since $p_k+\phi((W^{(j)})^{\infty})\leq p_k+\phi((W^{(k)})^{\infty})$ and
$[\ov{W}]<_{p_k}[W^{+}]$. 
This proves (\ref{set:discrete}) and (\ref{leqD}). \par
We now show the following 
claim: 
\begin{claim}\label{cla:a-2-1}
(1) \begin{align}\label{eqn:a-2-1}
\min([W^{+}]\cap \T^{+})=W^{+}(\ov{W})^{\infty},
\end{align}
where we consider the minimum with respect to $<_{p_k}$. In particular, if $x$ is a sequence over $\{\ov{1},0,1\}$ in which some word of length $|W|$ outside $\F$ occurs infinitely often, then $H_{p_k}(\phi(x))\geq D$.\\
(2) 
For any positive integer $r$, we have 
\[
\limsup_{n\to\infty}
\sigma^{n} \left(
\big(W^{+}(\ov{W})^r\ov{U}\big)^{\infty}
\right)
=\big(W^{+}(\ov{W})^r\ov{U}\big)^{\infty}.
\]
In particular, 
\[
W^{+}(\ov{W})^{\infty}=
\lim_{m\to\infty}
\limsup_{n\to\infty} \sigma^n((W^{+}(\ov{W})^m\ov{U})^{\infty}).
\]
\end{claim}
\begin{proof}
(1) 
Write any $\un{t}\in [W^{+}]\cap \T^{+}$ as $W^{+}V_1V_2\cdots$ with $|V_i|=|W|$. 
Each $V_i$ belongs to $\F^{+}$, so $V_i\ge_{lex} \ov{W}$. 
Thus $W^{+}(\ov{W})^{\infty}\le_{lex}\un{t}$, and the same comparison holds for $\le_{p_k}$ by (\ref{eqn:abs_b}). 
Since $W^{+}(\ov{W})^{\infty}\in [W^+]$, it suffices to prove 
\begin{align}\label{eqn:a-2-2}
W^{+}(\ov{W})^{\infty}\in \T^{+}
\end{align}
to establish the minimum in (\ref{eqn:a-2-1}). 
For the proof of (\ref{eqn:a-2-2}), it suffices to verify for any 
$m\geq 1$ that 
\begin{align}\label{eqn:a-2-3}
(\ov{W})^{\infty}
\leq_{lex} 
\sigma^m(W^{+}(\ov{W})^{\infty})
\leq_{lex} 
W^{+}(\ov{W})^{\infty}
\end{align}
by Lemma \ref{lem:a-2-2} and Corollary \ref{cor:a-2-1}. 
(\ref{eqn:a-2-3}) is clear if $m\geq |W|$ 
because 
\[(\ov{W})^{\infty}\leq_{lex} \sigma^{\ell}((\ov{W})^{\infty})\leq_{lex} W^{\infty} \leq_{lex} W^{+}(\ov{W})^{\infty} \]
for any $\ell\geq 0$ (see also (\ref{eqn:qqqq})). 
In what follows, we assume that $1\leq m\leq |W|-1$. 
Then we have 
\begin{align}\label{subword1}
W^{+}[m+1,|W|]>_{lex}
W[m+1,|W|]\geq_{lex}
\ov{W}[1,|W|-m],
\end{align}
and so 
\[
(\ov{W})^{\infty}
\leq_{lex} 
\sigma^m(W^{+}(\ov{W})^{\infty}).
\]
We now prove that 
\begin{align}\label{eqn:a-2-4}
W[m+1,|W|]<_{lex}W[1,|W|-m].
\end{align}
Suppose on the contrary that 
\[
W[m+1,|W|]\geq_{lex}W[1,|W|-m].
\]
Combining the above relation and 
\[
W[1,m]\geq_{lex} W[1+|W|-m,|W|],
\]
we get 
\[
(W[m+1,|W|]W[1,m])^{\infty}\geq_{lex} W^{\infty},
\]
and so, by (\ref{eqn:qqqq}),  
\[
(W[m+1,|W|]W[1,m])^{\infty}= W^{\infty},
\]
which contradicts the fact that the minimal period of $W^{\infty}$ is 
$|W|$ (see Remark \ref{rem:a-2-1}). 
Thus, we obtain (\ref{eqn:a-2-4}). (\ref{eqn:a-2-4}) implies 
\[
W^{+}[m+1,|W|]\leq_{lex}W[1,|W|-m]
\]
and 
\begin{align}\label{subword2}
W^{+}[m+1,|W|]\ov{W}[1,m]
\leq_{lex}W[1,|W|-m]\ov{W}[1,m] \leq_{lex} W<_{lex} W^{+}. 
\end{align}
In fact, 
\[
\ov{W}[1,m] \leq_{lex} W[|W|-m+1,|W|]
\]
by (\ref{eqn:qqqq}). 
Hence, we deduce that 
\begin{align*}
\sigma^m(W^{+}(\ov{W})^{\infty})
=W^{+}[m+1,|W|](\ov{W})^{\infty}
\leq_{lex} 
W^{+}(\ov{W})^{\infty}.
\end{align*}
This proves (\ref{eqn:a-2-3}) and hence (\ref{eqn:a-2-1}). 

For the remaining assertion of (1), suppose some word of length $|W|$ outside $\F$ occurs infinitely often in $x$. 
If blocks outside $\F^+$ occur infinitely often,
then, by the definition of $\F^+$,
we have $[W^+]<_{p_k}[v]$ for every such block $v$.
Since $W^+(\ov{W})^\infty\in[W^+]$,
each such occurrence gives a distance greater than $D$. 
Otherwise a tail of $x$ belongs to $\T^{+}$. 
Since $\F^{+} \backslash\F=\{W^{+}\}$, the word $W^{+}$ occurs infinitely often in that tail. 
Each occurrence gives a distance at least $D$ by (\ref{eqn:a-2-1}). 
In both cases Lemma \ref{lemma:condforthreeletters} (3) gives $H_{p_k}(\phi(x))\geq D$.

(2) For any positive integer $r$, put 
\[Q_r:= W^{+}(\ov{W})^r\ov{U}, \quad q_r:=|Q_r|. \]
For the proof of the second statement of Claim \ref{cla:a-2-1}, it suffices to show for any integer $n$ with $1\leq n< q_r$ that 
\begin{align}\label{periodicity}
    \sigma^n(Q_r^{\infty})<_{p_k} Q_r^{\infty}. 
\end{align}
 If $1\leq n\leq |W|-1$, then (\ref{subword1}) and (\ref{subword2}) show that the prefix of length $|W|$ of $\sigma^n(Q_r^{\infty})$ belongs to $\F$. 
Hence (\ref{periodicity}) follows. 
If $|W|\leq n<q_r $, then (\ref{periodicity}) follows from (\ref{eqn:qqqq}) and Lemma \ref{lem:a-2-2} and Corollary \ref{cor:a-2-1} because the prefix of $\sigma^n(Q_r^{\infty})$ with length $|W|$ is a cyclic shift of $W$. 
Indeed, $\ov{W}=\ov{U}U$ and the first $|W|-1$ digits of $W^{+}$ coincide with those of $W$, so even a window crossing the period boundary continues the alternating blocks $\ov{U}$, $U$ until its end. 
This proves (\ref{periodicity}). 
Moreover, we note that $q_r$ is the minimal period of $Q_r^{\infty}$. 
\end{proof}
Put 
\begin{align*}
    d_r:=H_{p_k}(\phi(Q_r^{\infty}))\in \LL(b;p_k).
\end{align*}
By (\ref{periodicity}) and Lemma \ref{lemma:condforthreeletters}(3), 
\[d_r=\phi(Q_r^{\infty})-p_k\to D \mbox{ as $r \to\infty$}.\]
Indeed, $Q_r^{\infty}$ and $W^{+}(\ov{W})^{\infty}$ share a prefix of length $(r+1)|W|$. 
The words $Q_r^{\infty}$ have distinct least periods $q_r=(r+3/2)|W|$. 
By the injectivity of $\phi$, the $d_r$ are pairwise distinct, so $D$ is an accumulation point. \par
Let $h=H_{p_k}(\xi)<D<b^{-1}$. By Lemma \ref{lemma:condforthreeletters}(1),(2), there is a ternary word $x$ with $h=H_{p_k}(\phi(x))$. 
By Claim \ref{cla:a-2-1}(1), each length-$|W|$ word outside $\F$ occurs only finitely often. 
There are only finitely many such words, so a tail of $x$ belongs to $\T$. 
Discarding a finite prefix leaves the limsup unchanged, hence $h\in \Xi$. 
Together with (\ref{set:discrete}) and (\ref{leqD}) this gives $\LL(b;p_k)\cap [0,D)=\Xi=\Xi'$. 
This set is finite, so $g(p_k)=D$. 
This completes the proof of Theorem \ref{thm:2}. 
\qed

\section{Problems}\label{sec:problems}
\begin{enumerate}
\item Is $g$ a continuous function?
\item Let 
\[
\mathcal{B}:=\{\eta\in \R\mid 
[0,g(\eta))\cap \LL(b;\eta) \mbox{ is an infinite set}
\}.
\]
Does $\mathcal{B}$ have Lebesgue measure zero?
\item Estimate the Hausdorff dimension of
$[0,x)\cap\LL(b;\eta)$ for $0\le x\le 1/2$.
For results in the homogeneous case, see
\cite{Ak-Ka:21,AkiyamaKaneko2022Corr}.  
\item Extend the definition of the inhomogeneous multiplicative Lagrange spectrum to quadratic units $\beta>1$ and, more generally, to sequences of the form  
$\xi_1 \beta_1^n+\xi_2\beta_2^n-\eta$, where 
$\xi_1,\xi_2, \beta_1,\beta_2,$ and $\eta$ are real numbers with $\beta_1,\beta_2>1$. 
\item Extend the definition to $\beta$-expansions defined by $T_{\beta}(x)=\{\beta x\}$. 
\end{enumerate}
\section*{Acknowledgements}
The author thanks Professor Shigeki Akiyama for helpful discussions and for communicating the observation leading to Proposition \ref{prop:newrel} and the proof of Lemma \ref{lem:a-2-1}. 
The author also thanks Professor Wolfgang Steiner for helpful comments. 

This work was supported by JSPS KAKENHI Grant Number 24K06641. 

The author used ChatGPT to assist with drafting parts of the manuscript, language editing, checking mathematical arguments, and improving the presentation of some proofs. The author takes full responsibility for the content of this paper.
\bibliographystyle{plain}
\bibliography{myreference_reorganized.bib}
\end{document}